\documentclass[12pt]{amsart}

\usepackage{amsmath, amscd, amssymb, latexsym}
\usepackage{graphicx}
\usepackage{mathptmx}
\usepackage{esint}
\usepackage{booktabs}
\usepackage[hidelinks]{hyperref}

\newtheorem{theorem}{Theorem}[section]
\newtheorem{lemma}[theorem]{Lemma}
\newtheorem{proposition}[theorem]{Proposition}
\newtheorem{corollary}[theorem]{Corollary}

\newtheorem{remark}[theorem]{Remark}

\begin{document}

\title[A sharp Buser inequality]{A sharp Buser inequality on closed manifolds with nonnegative Ricci curvature}

\author{Mijia Lai}
\address{School of Mathematical Sciences, Shanghai Jiao Tong University}
\email{laimijia@sjtu.edu.cn}
\author{Guangzhi Sun}
\address{School of Mathematical Sciences, Shanghai Jiao Tong University}
\email{sunguangzhi@sjtu.edu.cn}

\date{}

\begin{abstract}
We prove the sharp Buser inequality $\lambda_1\leq(\pi^2/4)h^2$ on closed connected Riemannian manifolds with nonnegative Ricci curvature, where $\lambda_1$ is the first positive eigenvalue of $-\Delta$ and $h$ is the Cheeger constant. We classify all equality cases in terms of mapping tori and dihedral quotients satisfying an explicit spectral condition.

As an application, we solve the half-volume isoperimetric problem on arbitrary flat tori. For a flat torus $T_\Lambda=\mathbb R^n/\Lambda$, we show that $h=4\alpha$, where $\alpha$ is the length of a shortest nonzero vector of the dual lattice $\Lambda^*$. Together with the classical formula $\lambda_1=4\pi^2\alpha^2$, this shows that every flat torus attains equality in the sharp Buser inequality. Our rigidity theorem then implies that the Cheeger minimizers and the half-volume isoperimetric regions are precisely the half-volume slabs orthogonal to shortest nonzero vectors of $\Lambda^*$.
\end{abstract}
\maketitle

\section{Introduction}

Let $(M^n,g)$ be a closed connected Riemannian manifold of dimension $n\geq2$, and denote by $\lambda_1(M)$ the first nonzero eigenvalue of $-\Delta$ and by $V=\operatorname{vol}(M)$ its volume. The Cheeger constant of $M$ is defined by
\[
h(M)=\inf_E\frac{\operatorname{Per}(E)}{\min\{\operatorname{vol}(E),V-\operatorname{vol}(E)\}},
\]
where the infimum is taken over all sets of finite perimeter with volume strictly between $0$ and $V$. In his celebrated work, Cheeger \cite{Cheeger1970} established the inequality
\[
\lambda_1(M)\geq\frac14h(M)^2.
\]
The constant $1/4$ is optimal among closed Riemannian manifolds, as shown by Buser \cite{Buser1978}.

A converse inequality under a lower Ricci curvature bound was established by Buser \cite{Buser1982} in 1982. He proved that if $\operatorname{Ric}_g\geq-(n-1)\delta^2g$ for some $\delta\geq0$, then
\[
\lambda_1(M)\leq2(n-1)\delta h(M)+10h(M)^2.
\]
Ledoux \cite{Ledoux1994,Ledoux2004} subsequently developed a heat semigroup approach to Buser's inequality and obtained dimension-independent estimates. More recently, De Ponti and Mondino \cite{DePontiMondino2021} established improved Buser inequalities in the general setting of $\mathsf{RCD}(K,\infty)$ spaces. Their estimates are sharp for positive curvature lower bounds, with the corresponding rigidity established by De Ponti, Mondino and Semola \cite{DePontiMondinoSemola2021}. In the case of nonnegative Ricci curvature, their result yields
\[
\lambda_1(M)\leq C_{\mathrm{DM}}h(M)^2,\qquad
C_{\mathrm{DM}}=\frac4\pi\inf_{t>0}\frac{t}{(1-e^{-t})^2}=3.12632\ldots.
\]

In this paper, we determine the optimal constant in Buser's inequality for closed Riemannian manifolds with nonnegative Ricci curvature.

\begin{theorem}\label{thm:sharp-buser}
Let $(M^n,g)$ be a closed connected Riemannian manifold with nonnegative Ricci curvature. Then
\begin{equation}\label{eq:sharp-buser}
\lambda_1(M)\leq\frac{\pi^2}{4}h(M)^2.
\end{equation}
The constant $\pi^2/4$ is optimal in every dimension.
\end{theorem}

The optimal constant is suggested by the circle of circumference $L$, for which $\lambda_1=4\pi^2/L^2$ and $h=4/L$. More generally, equality in \eqref{eq:sharp-buser} holds on every Riemannian product $\mathbb S^1_L\times F$, where $F$ is a closed connected Riemannian manifold with nonnegative Ricci curvature satisfying $\lambda_1(F)\geq4\pi^2/L^2$.

Our proof follows the geometric approach of Buser \cite{Buser1982}, subsequently refined by Agol and Benson \cite{Benson2015}, combining the Heintze--Karcher volume comparison theorem \cite{HeintzeKarcher1978} with the variational characterization of the first eigenvalue. A key observation is that the mean curvature contributions from the two sides of an isoperimetric hypersurface have opposite signs. By introducing a volume coordinate associated with the signed distance to the hypersurface, we construct a single test function on the whole manifold that exploits this cancellation. The argument also yields a stronger inequality involving the mean curvature of an arbitrary isoperimetric hypersurface, which we establish in Section~\ref{sec:sharp-buser}.

The equality case in Theorem~\ref{thm:sharp-buser} exhibits a remarkable rigidity. Let $(F^{n-1},g_F)$ be a closed connected Riemannian manifold with nonnegative Ricci curvature and equip $\mathbb R\times F$ with the product metric. For $L>0$, consider the following two families of compact Riemannian quotients.

\begin{itemize}
\item[\textnormal{(I)}] \emph{Mapping tori.}
Given an isometry $A$ of $F$, take the quotient of $\mathbb R\times F$ by the cyclic group generated by
\[
T(t,x)=(t+L,Ax).
\]

\item[\textnormal{(II)}] \emph{Dihedral quotients.}
Given two fixed-point-free isometric involutions $B_0,B_1$ of $F$, take the quotient of $\mathbb R\times F$ by the group generated by
\[
R_0(t,x)=(-t,B_0x),\qquad R_1(t,x)=(L-t,B_1x).
\]
\end{itemize}

In both cases, the function $u(t,x)=\cos(2\pi t/L)$ descends to the quotient and is an eigenfunction with eigenvalue $4\pi^2/L^2$.

\begin{theorem}\label{thm:buser-rigidity}
Let $(M^n,g)$ be a closed connected Riemannian manifold with nonnegative Ricci curvature. Then the following statements are equivalent.
\begin{enumerate}
\item[(i)] Equality holds in \eqref{eq:sharp-buser}.
\item[(ii)] There exists a first eigenfunction $u$ satisfying
\begin{equation}\label{eq:intro-extremal-eigenfunction}
|\nabla u|^2=\lambda_1(M)(1-u^2).
\end{equation}
\item[(iii)] The manifold $M$ is isometric to a quotient of Type~\textnormal{(I)} or Type~\textnormal{(II)} for which $\cos(2\pi t/L)$ is a first eigenfunction.
\end{enumerate}
Moreover, if any of the above conditions holds, then
$
\lambda_1(M)=\frac{4\pi^2}{L^2}, h(M)=\frac4L,
$
and every Cheeger minimizer is, up to a set of measure zero, the image of the region
\[
\{(t,x)\in\mathbb R\times F:\cos(2\pi t/L)<0\}
\]
in a suitable quotient representation of $M$. Its boundary is smooth and totally geodesic, with two connected components in Type~\textnormal{(I)} and one connected component in Type~\textnormal{(II)}.
\end{theorem}

Theorem~\ref{thm:buser-rigidity} reveals a connection between the rigidity of Buser's inequality and the classical gradient estimates for eigenfunctions. Under nonnegative Ricci curvature, the gradient estimate
\[
|\nabla u|^2\leq\lambda_1(M)(1-u^2),\qquad \|u\|_{L^\infty(M)}=1,
\]
plays a fundamental role in the eigenvalue comparison theory developed by Li and Yau \cite{LiYau1980} and Zhong and Yang \cite{ZhongYang1984}. The sharp Zhong--Yang estimate $\lambda_1(M)\geq\pi^2/\operatorname{diam}(M)^2$ and its rigidity theorem due to Hang and Wang \cite{HangWang2007} illustrate the close relationship between eigenfunction gradient estimates and the global geometry of the underlying manifold.

More recently, Xu and Xue \cite{XuXue2025} studied the rigidity of the gradient estimate itself and established a Riemannian product structure on the corresponding connected component of the regular set when equality is attained at a regular point. As observed by Tran \cite{Tran2026}, the passage from a local product structure to a global splitting must account for possible identifications by nontrivial isometries. Related quotient structures also arise in his rigidity theorem for the first basic eigenvalue of a singular Riemannian foliation.

In our setting, equality in Buser's inequality yields the global gradient identity \eqref{eq:intro-extremal-eigenfunction}. A central ingredient in the classification is the observation that the symmetric tensor
\[
P=\frac1{\lambda_1(M)}\bigl(du\otimes du-u\nabla^2u\bigr)
\]
defines a parallel orthogonal projection of rank one on the entire manifold. This provides a direct extension of the local splitting across the critical set of $u$ and accommodates the possibility that the resulting parallel line distribution is nonorientable. In Section~\ref{sec:rigidity}, we also give an explicit spectral criterion for the cosine function in Theorem~\ref{thm:buser-rigidity}\textnormal{(iii)} to be a first eigenfunction of the quotient.

As an application of the preceding results, we consider the half-volume isoperimetric problem on flat tori. In dimension two, the isoperimetric problem for arbitrary flat tori is classical \cite{HowardsHutchingsMorgan1999}. In higher dimensions, the sharp half-volume inequality for the standard cubic torus goes back to Hadwiger \cite{Hadwiger1972}, and its extension to rectangular flat tori is well known \cite{Ros2005,AHK2019}.

Recently, OpenAI \cite{OpenAI2026} resolved the isoperimetric conjecture for the cubic flat three-torus, determining the entire isoperimetric profile and classifying all minimizing regions. The corresponding relative isoperimetric problem in the three-dimensional cube was solved independently by Deng, Li and Liu \cite{DengLiLiu2026}, who further extended their result to arbitrary three-dimensional rectangular boxes. In arbitrary dimensions, Yu \cite{Yu2026} obtained a classification of isoperimetric regions in a dimension-independent neighborhood of half volume for products of identical circles.

For general flat tori, the absence of an orthogonal product structure presents a substantial difficulty for classical symmetrization arguments. Already in dimension three, the classification of isoperimetric regions for arbitrary lattices is part of the classical periodic isoperimetric problem discussed by Ros \cite[Section~1.6]{Ros2005}. Recently, Milman \cite{Milman2026} established general spectral and isoperimetric bounds for flat tori in terms of geometric parameters of lattice fundamental domains.

As an application of the sharp Buser inequality and its rigidity theorem, we determine the exact Cheeger constant and classify all half-volume isoperimetric regions on arbitrary flat tori in every dimension. Our approach applies uniformly to all lattices, without any assumption of an orthogonal product structure.

 Let $\Lambda\subset\mathbb R^n$ be a full-rank lattice and let $T_\Lambda=\mathbb R^n/\Lambda$ be the associated flat torus of volume $V$. Denote by
\[
\Lambda^*=\{\xi\in\mathbb R^n:\langle\xi,\ell\rangle\in\mathbb Z
\text{ for every }\ell\in\Lambda\},\qquad
\alpha=\min_{\xi\in\Lambda^*\setminus\{0\}}|\xi|
\]
the dual lattice and the length of its shortest nonzero vector, respectively. The Fourier decomposition of the Laplacian gives $\lambda_1(T_\Lambda)=4\pi^2\alpha^2$. Hence Theorem~\ref{thm:sharp-buser} implies $h(T_\Lambda)\geq4\alpha$, while a half-volume slab associated with a shortest dual lattice vector gives the reverse inequality. The rigidity statement in Theorem~\ref{thm:buser-rigidity} further determines all minimizing regions.

Writing $I_\Lambda(v)$ for the isoperimetric profile of $T_\Lambda$, we obtain our third main result. The reader is referred to Section~\ref{sec:sharp-buser}  for the basic setting and knowledge on the isoperimetric problem. 

\begin{theorem}\label{thm:flat-torus}
Let $T_\Lambda=\mathbb R^n/\Lambda$ be an arbitrary flat torus of volume $V$, and let $\alpha$ denote the length of a shortest nonzero vector of the dual lattice $\Lambda^*$. Then
\begin{equation}\label{eq:flat-cheeger}
h(T_\Lambda)=4\alpha,\qquad I_\Lambda(V/2)=2V\alpha.
\end{equation}
In particular, every set $E\subset T_\Lambda$ of finite perimeter and volume $V/2$ satisfies
\begin{equation}\label{eq:flat-half-volume}
\operatorname{Per}(E)\geq2V\alpha.
\end{equation}
Equality holds if and only if, up to a set of measure zero,
\begin{equation}\label{eq:flat-slab}
E=\{x\in T_\Lambda:\langle\xi,x\rangle\bmod1\in J\},
\end{equation}
where $\xi\in\Lambda^*$ satisfies $|\xi|=\alpha$ and $J\subset\mathbb R/\mathbb Z$ is an interval of length $1/2$.

Every Cheeger minimizer is of this form. In particular, the half-volume isoperimetric region is unique up to translation if and only if the shortest nonzero dual lattice vector is unique up to sign.
\end{theorem}

The remainder of the paper is organized as follows. In Section~\ref{sec:sharp-buser}, we establish a two-sided volume comparison for the signed distance to an isoperimetric hypersurface and prove Theorem~\ref{thm:sharp-buser}. Section~\ref{sec:rigidity} is devoted to the classification of equality cases and the proof of Theorem~\ref{thm:buser-rigidity}. Finally, in Section~\ref{sec:flat-tori}, we apply these results to the half-volume isoperimetric problem on flat tori and prove Theorem~\ref{thm:flat-torus}.

\section{A sharp Buser inequality via isoperimetric hypersurfaces}
\label{sec:sharp-buser}

Throughout this section, $(M^n,g)$ is a closed connected Riemannian manifold of dimension $n\geq2$ with nonnegative Ricci curvature. We write $V=\operatorname{vol}(M)$ and adopt the convention $\Delta=\operatorname{div}\nabla$. The purpose of this section is to establish the following refinement of Theorem~\ref{thm:sharp-buser} for arbitrary isoperimetric regions.

\begin{theorem}\label{thm:refined-buser}
Let $E\subset M$ be an isoperimetric region of volume $v\in(0,V/2]$, and let $A=\operatorname{Per}(E)$. Denote by $H$ the mean curvature of the regular part of $\partial E$ with respect to the outward unit normal, defined as the sum of the principal curvatures. Then
\begin{equation}\label{eq:refined-buser}
\lambda_1(M)+\frac{\pi^2-6}{12}H^2
\leq\frac{\pi^2}{4}\left(\frac Av\right)^2.
\end{equation}
\end{theorem}

The proof combines the Heintze--Karcher comparison theorem \cite{HeintzeKarcher1978} with the variational characterization of the first eigenvalue. The principal observation is that, upon replacing the signed distance to an isoperimetric hypersurface by a suitable volume coordinate, the Riemannian volume becomes a constant multiple of Lebesgue measure, while the mean curvature enters the gradient estimate through an affine function. This allows us to exploit the opposite signs of the mean curvature contributions from the two sides of the hypersurface.

We briefly recall the isoperimetric problem on a closed Riemannian manifold $(M^n,g)$ of volume $V$. Given $v\in(0,V)$, the problem is to minimize perimeter among all sets of finite perimeter in $M$ enclosing volume $v$. The associated \emph{isoperimetric profile} is defined by
\[
I_M(v)=\inf\{\operatorname{Per}(E):E\subset M,\ \operatorname{vol}(E)=v\}.
\]
A set attaining this infimum is called an \emph{isoperimetric region} of volume $v$. The existence of such regions for every prescribed volume follows from compactness and lower semicontinuity for sets of finite perimeter. Since a set and its complement have the same perimeter, we have $I_M(v)=I_M(V-v)$. In particular, the Cheeger constant can be expressed as
\[
h(M)=\inf_{0<v\leq V/2}\frac{I_M(v)}{v}.
\]
For a general account of the isoperimetric problem in Riemannian geometry, we refer the reader to Ros~\cite{Ros2005}.

Now let $E$ be an isoperimetric region as in Theorem~\ref{thm:refined-buser}. We identify $E$ with its open representative consisting of points of density one and write
\[
\Sigma=\partial E,\qquad A=\operatorname{Per}(E),\qquad a=\frac vA,\qquad b=\frac{V-v}{A}.
\]
In particular, $0<a\leq b$.

By the classical regularity theory for volume-constrained perimeter minimizers, $\Sigma$ decomposes into a smooth embedded hypersurface $\Sigma_{\mathrm{reg}}$ and a closed singular set $\Sigma_{\mathrm{sing}}$ of Hausdorff dimension at most $n-8$. Moreover, $\mathcal H^{n-1}(\Sigma_{\mathrm{reg}})=A$, and the regular part has constant mean curvature
\[
H=\operatorname{tr}_{T\Sigma_{\mathrm{reg}}}\nabla\nu,
\]
where $\nu$ denotes the outward unit normal. We refer to \cite[Section~3]{APPS2025} and the references therein for these regularity results. In particular, our convention gives positive mean curvature to the boundary of a Euclidean ball with respect to its outward unit normal.

Let $\rho$ denote the signed distance to $\Sigma$, defined by
\[
\rho(x)=
\begin{cases}
-d(x,\Sigma),&x\in E,\\
d(x,\Sigma),&x\in M\setminus E.
\end{cases}
\]
Then $\rho$ is $1$-Lipschitz and $|\nabla\rho|=1$ almost everywhere on $M$. By the coarea formula, its distribution is absolutely continuous with respect to Lebesgue measure. More precisely, writing
\[
m(t)=\frac1A\mathcal H^{n-1}(\{\rho=t\})
\]
for almost every $t\in\mathbb R$, we have $\rho_\#(d\operatorname{vol})=A m(t)\,dt$.

Define
\begin{equation}\label{eq:volume-coordinate-definition}
z(t)=\int_0^t m(s)\,ds,\qquad Z(x)=z(\rho(x)).
\end{equation}
Equivalently,
\[
Z(x)=\frac1A\bigl(\operatorname{vol}\{y\in M:\rho(y)<\rho(x)\}-v\bigr).
\]
We call $Z$ the \emph{volume coordinate} associated with $E$.

\begin{lemma}\label{lem:volume-coordinate}
The normalized density of the signed distance satisfies
\begin{equation}\label{eq:affine-density}
0\leq m(t)\leq1+Hz(t)
\qquad\text{for almost every }t\in\mathbb R.
\end{equation}
Consequently, $Z$ is a Lipschitz function with values in $[-a,b]$ satisfying
\begin{equation}\label{eq:volume-coordinate}
Z_\#(d\operatorname{vol})=A\,ds\big|_{[-a,b]},
\qquad |\nabla Z|\leq1+HZ\quad\text{a.e. on }M.
\end{equation}
In particular,
\begin{equation}\label{eq:mean-curvature-bound}
-\frac1b\leq H\leq\frac1a,\qquad |H|a\leq1.
\end{equation}
\end{lemma}

\begin{proof}
We first establish the normal integration formula for the signed distance, taking into account the possible singularities of the isoperimetric boundary and its normal cut locus.

Every nearest point on $\Sigma$ to a point of $M\setminus\Sigma$ belongs to $\Sigma_{\mathrm{reg}}$. This is a classical observation in the proof of isoperimetric comparison theorems. See \cite[Proposition~2.9]{Milman2015} and \cite[Section~3]{APPS2025}.

Indeed, let $x\in M\setminus\Sigma$ and let $p\in\Sigma$ satisfy $d(x,p)=d(x,\Sigma)$. Choose a unit-speed minimizing geodesic $\gamma$ from $p$ to $x$. For sufficiently small $\varepsilon>0$, the geodesic ball $B_\varepsilon(\gamma(\varepsilon))$ has smooth boundary, contains $p$ on its boundary, and satisfies
\[
B_\varepsilon(\gamma(\varepsilon))
\subset B_{d(x,\Sigma)}(x)\subset M\setminus\Sigma.
\]
Thus $\Sigma$ admits a supporting ball at $p$. Upon rescaling in normal coordinates centered at $p$, every tangent cone to $\Sigma$ is contained in a closed half-space of $T_pM$ whose boundary passes through the origin. By the half-space regularity criterion for isoperimetric boundaries, $p$ is a regular point.

It follows from the first variation of length that every minimizing geodesic from $\Sigma$ to a point of $M\setminus\Sigma$ starts orthogonally from $\Sigma_{\mathrm{reg}}$.

For $p\in\Sigma_{\mathrm{reg}}$ and $\sigma\in\{-1,1\}$, consider the normal exponential map
\[
\Phi_\sigma(p,t)=\exp_p(\sigma t\nu_p),\qquad t\geq0,
\]
and define the corresponding cut time by
\[
\tau_\sigma(p)=\sup\{t\geq0:\rho(\Phi_\sigma(p,t))=\sigma t\}.
\]
The sign $\sigma=1$ corresponds to the exterior of $E$, while $\sigma=-1$ corresponds to its interior.

Since $\rho$ is $1$-Lipschitz, the set of times for which the defining equality holds is precisely $[0,\tau_\sigma(p)]$. The smoothness of $\Sigma$ near $p$ implies that $\tau_\sigma(p)>0$, and compactness of $M$ gives $\tau_\sigma(p)\leq\operatorname{diam}(M)$. Moreover, for every $t\geq0$,
\[
\{p\in\Sigma_{\mathrm{reg}}:\tau_\sigma(p)\geq t\}
=\{p\in\Sigma_{\mathrm{reg}}:\rho(\Phi_\sigma(p,t))=\sigma t\}.
\]
Hence $\tau_\sigma$ is Borel measurable.

The normal exponential map $\Phi_\sigma$ is injective and nonsingular on
\[
\mathcal D_\sigma=\{(p,t):p\in\Sigma_{\mathrm{reg}},\ 0<t<\tau_\sigma(p)\}.
\]
Indeed, if two distinct minimizing normal segments met at a point before the cut time of one of them, extending that segment slightly beyond the intersection would produce a minimizing broken geodesic with a nontrivial corner, contradicting the first variation formula. Nonsingularity follows from the standard focal point theorem, since a normal geodesic cannot remain minimizing from a smooth hypersurface beyond a focal point. This argument applies locally to the smooth part of $\Sigma$ around the initial point.

For each $\sigma$, the graph
\[
\mathcal C_\sigma=\{(p,\tau_\sigma(p)):p\in\Sigma_{\mathrm{reg}}\}
\]
has zero $n$-dimensional product measure by Fubini's theorem. Since $\Phi_\sigma$ is smooth and locally Lipschitz, its image $\Phi_\sigma(\mathcal C_\sigma)$ has zero Riemannian volume. Here one may work in countably many relatively compact coordinate charts of $\Sigma_{\mathrm{reg}}\times\mathbb R$, so no compactness assumption on $\Sigma_{\mathrm{reg}}$ is needed.

By the preceding nearest-point argument, every point of $M\setminus\Sigma$ is reached by a minimizing normal segment from $\Sigma_{\mathrm{reg}}$. Consequently, the images of $\mathcal D_+$ and $\mathcal D_-$ cover $M$ up to a set of zero volume.

Let $J_\sigma(p,t)$ denote the normal Jacobian of $\Phi_\sigma$ before the cut time, normalized by $J_\sigma(p,0)=1$. We extend it by setting
\[
J_\sigma(p,t)=0\qquad\text{for }t\geq\tau_\sigma(p).
\]
The area formula now gives, for every nonnegative Borel function $\varphi$ on $\mathbb R$,
\[
\int_M\varphi(\rho)\,d\operatorname{vol}
=\sum_{\sigma=\pm1}\int_{\Sigma_{\mathrm{reg}}}\int_0^\infty
\varphi(\sigma t)J_\sigma(p,t)\,dt\,dA(p).
\]
Comparing this identity with the coarea formula yields
\begin{equation}\label{eq:normal-integration}
m(\sigma t)=\frac1A\int_{\Sigma_{\mathrm{reg}}}J_\sigma(p,t)\,dA(p)
\qquad\text{for almost every }t>0.
\end{equation}

Fix $p\in\Sigma_{\mathrm{reg}}$ and $\sigma\in\{-1,1\}$, and write $\gamma(t)=\Phi_\sigma(p,t)$, $J(t)=J_\sigma(p,t)$ and $\tau=\tau_\sigma(p)$. For $0<t<\tau$, let $S(t)$ denote the shape operator of the parallel hypersurface with respect to $\dot\gamma(t)$. The normal Riccati equation gives
\[
(\log J)'=\operatorname{tr}S,\qquad
(\operatorname{tr}S)'=-|S|^2-\operatorname{Ric}(\dot\gamma,\dot\gamma)\leq0.
\]
Since $(\log J)'(0)=\sigma H$, we obtain $J'(t)\leq\sigma HJ(t)$ for $0<t<\tau$. Integrating along the normal geodesic yields
\begin{equation}\label{eq:integrated-jacobian}
J(t)\leq1+\sigma H\int_0^tJ(s)\,ds.
\end{equation}

We claim that \eqref{eq:integrated-jacobian} remains valid for every $t\geq0$ with the above extension of $J$. Indeed, taking the left limit at $\tau$ gives
\[
1+\sigma H\int_0^\tau J(s)\,ds
\geq\lim_{t\uparrow\tau}J(t)\geq0.
\]
The limit exists by smoothness of the normal exponential map up to the cut time. For $t\geq\tau$, the left-hand side of \eqref{eq:integrated-jacobian} vanishes, while its right-hand side remains equal to the preceding nonnegative quantity. This proves the claim for either sign of $\sigma H$.

Integrating \eqref{eq:integrated-jacobian} over $\Sigma_{\mathrm{reg}}$, dividing by $A$ and using \eqref{eq:normal-integration}, we obtain
\[
m(\sigma t)\leq1+\sigma H\int_0^tm(\sigma s)\,ds
=1+Hz(\sigma t)
\]
for almost every $t>0$. This proves \eqref{eq:affine-density}.

By the coarea formula,
\[
\int_{-\infty}^0m(t)\,dt=\frac vA=a,\qquad
\int_0^\infty m(t)\,dt=\frac{V-v}{A}=b.
\]
Thus $z$ is a nondecreasing absolutely continuous function with range $[-a,b]$. For every continuous function $\varphi$ on $[-a,b]$, we have
\[
\int_M\varphi(Z)\,d\operatorname{vol}
=A\int_{\mathbb R}\varphi(z(t))m(t)\,dt
=A\int_{-a}^b\varphi(s)\,ds.
\]
The last equality follows by applying the fundamental theorem of calculus to the composition of $z$ with a primitive of $\varphi$. This proves the pushforward identity in \eqref{eq:volume-coordinate}.

Since $z$ is bounded, \eqref{eq:affine-density} implies that $m$ is essentially bounded. Hence both $z$ and $Z$ are Lipschitz. Moreover, the absolute continuity of $\rho_\#(d\operatorname{vol})$ ensures that $z$ is differentiable at $\rho(x)$ for almost every $x\in M$. The chain rule and $|\nabla\rho|=1$ almost everywhere therefore give
\[
|\nabla Z|=m(\rho)|\nabla\rho|=m(\rho)\leq1+HZ
\qquad\text{a.e. on }M.
\]

Finally, \eqref{eq:affine-density} and the continuity of $z$ imply that $1+Hz(t)\geq0$ for every $t\in\mathbb R$. Since the range of $z$ is $[-a,b]$, we conclude that $1-Ha\geq0$ and $1+Hb\geq0$. This proves \eqref{eq:mean-curvature-bound}.
\end{proof}

We now apply Lemma~\ref{lem:volume-coordinate} to the Rayleigh quotient. The choice of the test function is guided by the affine factor $1+HZ$ in the gradient estimate.

\begin{proof}[Proof of Theorem~\ref{thm:refined-buser}]
For $w\in C^1([-a,b])$, write
\[
\overline w=\frac1{a+b}\int_{-a}^bw(s)\,ds.
\]
By the pushforward identity in \eqref{eq:volume-coordinate}, the function $w(Z)-\overline w$ has zero mean on $M$. The variational characterization of $\lambda_1(M)$ and Lemma~\ref{lem:volume-coordinate} yield
\begin{equation}\label{eq:one-dimensional-rayleigh}
\lambda_1(M)\int_{-a}^b(w-\overline w)^2\,ds
\leq\frac1A\int_M|\nabla w(Z)|^2\,d\operatorname{vol}
\leq\int_{-a}^b(1+Hs)^2w'(s)^2\,ds.
\end{equation}

Set $k=\pi/(2a)$ and define
\[
q(s)=
\begin{cases}
\cos(ks),&-a\leq s\leq a,\\
0,&a<s\leq b,
\end{cases}
\qquad
w(s)=k\int_0^s(1-Hr)q(r)\,dr.
\]
Since $\cos(ka)=0$, we have $w\in C^1([-a,b])$. The factor $1-Hs$ in $w'$ is chosen to compensate for the affine factor in the gradient estimate.

We first estimate the Dirichlet energy. By \eqref{eq:mean-curvature-bound}, $0\leq H^2s^2\leq1$ for $|s|\leq a$. Consequently,
\begin{equation}\label{eq:buser-energy}
\begin{aligned}
\int_{-a}^b(1+Hs)^2w'(s)^2\,ds
&=k^2\int_{-a}^a(1-H^2s^2)^2\cos^2(ks)\,ds\\
&\leq k^2\int_{-a}^a(1-H^2s^2)\cos^2(ks)\,ds\\
&=k^2a-k^2H^2a^3\left(\frac13-\frac2{\pi^2}\right).
\end{aligned}
\end{equation}

To estimate the left hand side, observe that on the symmetric interval $[-a,a]$,
\[
w(s)=\sin(ks)-kH\int_0^sr\cos(kr)\,dr.
\]
The second term is even in $s$. Hence the odd part of $w-\overline w$ on $[-a,a]$ is precisely $\sin(ks)$, independently of $H$. By orthogonality of odd and even functions,
\begin{equation}\label{eq:buser-variance}
\int_{-a}^b(w-\overline w)^2\,ds
\geq\int_{-a}^a(w-\overline w)^2\,ds
\geq\int_{-a}^a\sin^2(ks)\,ds=a.
\end{equation}

Combining \eqref{eq:one-dimensional-rayleigh}, \eqref{eq:buser-energy} and \eqref{eq:buser-variance}, we conclude that
\[
\lambda_1(M)\leq k^2-k^2H^2a^2\left(\frac13-\frac2{\pi^2}\right)
=\frac{\pi^2}{4a^2}-\frac{\pi^2-6}{12}H^2.
\]
Since $a=v/A$, this proves \eqref{eq:refined-buser}.
\end{proof}

\begin{proof}[Proof of Theorem~\ref{thm:sharp-buser}]
Let $I_M(v)$ denote the isoperimetric profile of $M$, defined by
\[
I_M(v)=\inf\{\operatorname{Per}(E):E\subset M,\ \operatorname{vol}(E)=v\}.
\]
The existence of isoperimetric regions on a closed manifold follows from compactness and lower semicontinuity for sets of finite perimeter. Applying Theorem~\ref{thm:refined-buser} to an isoperimetric region of volume $v\in(0,V/2]$ and discarding the nonnegative mean curvature term, we obtain
\[
\lambda_1(M)\leq\frac{\pi^2}{4}\left(\frac{I_M(v)}v\right)^2.
\]
Taking the infimum over $0<v\leq V/2$ and using
\[
h(M)=\inf_{0<v\leq V/2}\frac{I_M(v)}v
\]
proves \eqref{eq:sharp-buser}.

To verify sharpness in every dimension, let $\mathbb S^1_L$ denote the circle of circumference $L$ and let $F$ be a closed connected Riemannian manifold of dimension $n-1$ with nonnegative Ricci curvature, scaled so that $\lambda_1(F)\geq4\pi^2/L^2$. Consider the Riemannian product $M=\mathbb S^1_L\times F$. Then $\lambda_1(M)=4\pi^2/L^2$, while the product of a half-circle with $F$ gives $h(M)\leq4/L$. The reverse inequality follows from \eqref{eq:sharp-buser}. Thus
$
\lambda_1(M)=\frac{\pi^2}{4}h(M)^2,
$
which establishes the optimality of the constant.
\end{proof}

We conclude this section by extracting the geometric and analytic consequences of equality in the preceding argument. Recall that a Cheeger minimizer is a set attaining the infimum in the definition of $h(M)$. Such a minimizer exists on every closed Riemannian manifold. Indeed, the small-volume isoperimetric inequality prevents the volumes of a minimizing sequence, chosen to be at most $V/2$, from tending to zero. The assertion then follows from compactness and lower semicontinuity for sets of finite perimeter.

\begin{lemma}
\label{lem:buser-extremal-function}
Suppose that equality holds in \eqref{eq:sharp-buser}. Then every Cheeger minimizer $E$ has volume $V/2$, and the regular part of its boundary has zero mean curvature. Moreover, the associated volume coordinate $Z$ satisfies
\begin{equation}\label{eq:extremal-volume-coordinate}
|\nabla Z|=1\qquad\text{a.e. on }M.
\end{equation}
The function $u=\sin(\sqrt{\lambda_1}Z)$ is a smooth first eigenfunction satisfying
\begin{equation}\label{eq:buser-eigenfunction}
-\Delta u=\lambda_1u,\qquad |\nabla u|^2=\lambda_1(1-u^2),
\qquad \max_Mu=1,\quad\min_Mu=-1.
\end{equation}
Furthermore, $E=\{u<0\}$ up to a set of measure zero.
\end{lemma}

\begin{proof}
Let $E$ be an arbitrary Cheeger minimizer. Replacing $E$ by its complement if necessary, we may assume that $v=\operatorname{vol}(E)\leq V/2$. Then $E$ is isoperimetric at its prescribed volume and $A/v=h(M)$. By Theorem~\ref{thm:refined-buser},
\[
\lambda_1(M)+\frac{\pi^2-6}{12}H^2
\leq\frac{\pi^2}{4}h(M)^2=\lambda_1(M).
\]
Hence $H=0$.

With the notation of the proof of Theorem~\ref{thm:refined-buser}, we now have $k=\pi/(2a)=\sqrt{\lambda_1(M)}$ and
\[
w(s)=
\begin{cases}
\sin(ks),&-a\leq s\leq a,\\
1,&a<s\leq b.
\end{cases}
\]
In particular, $\overline w=(b-a)/(a+b)$. A direct computation gives
\[
\int_{-a}^b(w-\overline w)^2\,ds
=a+\frac{2a(b-a)}{a+b}.
\]
On the other hand, \eqref{eq:one-dimensional-rayleigh} with $H=0$ yields
\[
\lambda_1(M)\left(a+\frac{2a(b-a)}{a+b}\right)
\leq\int_{-a}^bw'(s)^2\,ds=k^2a.
\]
Since $\lambda_1(M)=k^2$ and $b\geq a$, we conclude that $a=b$, or equivalently $v=V/2$.

It follows that $Z_\#(d\operatorname{vol})=A\,ds|_{[-a,a]}$ and the function $u=\sin(kZ)$ has zero mean. Moreover,
\[
\int_M\sin^2(kZ)\,d\operatorname{vol}
=\int_M\cos^2(kZ)\,d\operatorname{vol}=Aa.
\]
Since $|\nabla Z|\leq1$ almost everywhere, we obtain
\[
\lambda_1\int_Mu^2\,d\operatorname{vol}
\leq\int_M|\nabla u|^2\,d\operatorname{vol}
=k^2\int_M\cos^2(kZ)|\nabla Z|^2\,d\operatorname{vol}
\leq k^2Aa.
\]
The first and last quantities coincide. Hence equality holds throughout. In particular, $u$ attains the first Rayleigh quotient and is therefore a weak first eigenfunction. Elliptic regularity gives $u\in C^\infty(M)$ and $-\Delta u=\lambda_1u$.

Equality in the gradient estimate gives
\[
\int_M\cos^2(kZ)(1-|\nabla Z|^2)\,d\operatorname{vol}=0.
\]
The integrand is nonnegative, and the pushforward identity implies that the sets $\{Z=a\}$ and $\{Z=-a\}$ have zero volume. Consequently, $|\nabla Z|=1$ almost everywhere on $M$, proving \eqref{eq:extremal-volume-coordinate}. We conclude that
\[
|\nabla u|^2=k^2\cos^2(kZ)=\lambda_1(1-u^2)
\]
almost everywhere, and hence everywhere by smoothness. The continuity of $Z$ and its distribution on $[-a,a]$ also give $\max_Mu=1$ and $\min_Mu=-1$.

Finally, since $z$ is nondecreasing and $z(0)=0$, the sets $E$ and $\{Z<0\}$ differ by at most a subset of $\{Z=0\}$, which has zero volume by \eqref{eq:volume-coordinate}. As $\sin(ks)$ has the same sign as $s$ on $[-a,a]$, we obtain $E=\{u<0\}$ up to a null set. Replacing $u$ by $-u$ gives the corresponding conclusion for the complementary region.
\end{proof}

The preceding lemma reduces the geometric classification of equality in the sharp Buser inequality to the study of a first eigenfunction satisfying the global gradient identity \eqref{eq:buser-eigenfunction}. In the next section, we show that this identity determines a parallel line distribution on $M$ and leads to the classification in Theorem~\ref{thm:buser-rigidity}.

\section{Rigidity and classification of the equality cases}
\label{sec:rigidity}

In this section, we prove Theorem~\ref{thm:buser-rigidity} and derive an explicit spectral criterion for the quotient spaces appearing in its statement. Throughout this section, $(M^n,g)$ is a closed connected Riemannian manifold with nonnegative Ricci curvature. We write
\[
\lambda=\lambda_1(M),\qquad k=\sqrt{\lambda},\qquad L=\frac{2\pi}{\sqrt{\lambda}}.
\]

The starting point is Lemma~\ref{lem:buser-extremal-function}, which shows that equality in the sharp Buser inequality forces the volume coordinate constructed in Section~\ref{sec:sharp-buser} to have unit gradient almost everywhere. We shall see that the corresponding eigenfunction equation further implies that this coordinate is harmonic on the regular set. The Bochner formula then yields a local Riemannian product structure. The essential steps are to extend the resulting parallel line distribution across the critical set and to determine the possible global identifications of the product factors.

We first establish a rigidity statement for eigenfunctions satisfying the gradient identity in Theorem~\ref{thm:buser-rigidity}. Related local splitting results arising from equality in eigenfunction gradient estimates were obtained in \cite{XuXue2025}. Our argument uses the volume coordinate to obtain a parallel line distribution on the regular set of $u$. To extend this distribution across the critical set, we construct a globally defined parallel orthogonal projection of rank one, that is, a smooth self-adjoint endomorphism $P$ of $TM$ satisfying
\[
\nabla P=0,\qquad P^2=P,\qquad \operatorname{tr}P=1.
\]

\begin{lemma}\label{lem:parallel-projection}
Suppose that $u$ is a nonconstant eigenfunction satisfying
\begin{equation}\label{eq:rigidity-eigenfunction}
-\Delta u=\lambda u,\qquad |\nabla u|^2=\lambda(1-u^2).
\end{equation}
Then the symmetric tensor
\begin{equation}\label{eq:parallel-projection}
P=\frac1\lambda\bigl(du\otimes du-u\nabla^2u\bigr)
\end{equation}
defines a parallel orthogonal projection of rank one on $M$. Moreover,
\begin{equation}\label{eq:global-hessian-identity}
\nabla^2u=-\lambda uP,\qquad P(\nabla u)=\nabla u,
\end{equation}
where we identify symmetric two-tensors with self-adjoint endomorphisms through the Riemannian metric.
\end{lemma}

\begin{proof}
By \eqref{eq:rigidity-eigenfunction}, we have $|u|\leq1$. Since $u$ is a nonconstant eigenfunction with positive eigenvalue, it changes sign, and evaluating the gradient identity at its maximum and minimum gives $\max_Mu=1$ and $\min_Mu=-1$.

Define
\[
Z=\frac1{\sqrt{\lambda}}\arcsin u,
\]
where $\arcsin$ takes values in $[-\pi/2,\pi/2]$. When $u$ arises from a Cheeger minimizer as in Lemma~\ref{lem:buser-extremal-function}, this definition agrees with the volume coordinate introduced in \eqref{eq:volume-coordinate-definition}, since $u=\sin(\sqrt{\lambda}Z)$ and $|Z|\leq\pi/(2\sqrt{\lambda})$.

Consider the regular set
\[
\mathcal U=\{x\in M:|\nabla u|(x)>0\}=\{x\in M:|u(x)|<1\}.
\]
On $\mathcal U$, the function $Z$ is smooth and satisfies
\[
|\nabla Z|^2=\frac{|\nabla u|^2}{\lambda(1-u^2)}=1.
\]
On the other hand, differentiating $u=\sin(kZ)$ gives
\[
\Delta u=k\cos(kZ)\Delta Z-k^2\sin(kZ)|\nabla Z|^2.
\]
Since $\Delta u=-\lambda u$, $|\nabla Z|=1$ and $\cos(kZ)>0$ on $\mathcal U$, we obtain
\begin{equation}\label{eq:harmonic-volume-coordinate}
|\nabla Z|=1,\qquad \Delta Z=0
\qquad\text{on }\mathcal U.
\end{equation}

Applying the Bochner formula to $Z$ on $\mathcal U$, we find
\[
0=\frac12\Delta|\nabla Z|^2
=|\nabla^2Z|^2+\langle\nabla Z,\nabla\Delta Z\rangle
+\operatorname{Ric}(\nabla Z,\nabla Z).
\]
The nonnegativity of the Ricci curvature and \eqref{eq:harmonic-volume-coordinate} imply
\begin{equation}\label{eq:volume-coordinate-hessian}
\nabla^2Z=0,\qquad \operatorname{Ric}(\nabla Z,\nabla Z)=0
\qquad\text{on }\mathcal U.
\end{equation}
In particular, $\nabla Z$ is a parallel unit vector field on each connected component of $\mathcal U$. Its local flow consists of isometries, and the regular level sets of $Z$ are totally geodesic.

We next extend the resulting line distribution across the critical set of $u$. Although $Z$ may fail to be differentiable at points where $u=\pm1$, the tensor $P$ defined by \eqref{eq:parallel-projection} is smooth on the whole manifold. On $\mathcal U$, using \eqref{eq:volume-coordinate-hessian}, we have
\[
du=k\cos(kZ)\,dZ,\qquad
\nabla^2u=-\lambda u\,dZ\otimes dZ.
\]
Consequently,
\[
P=\frac1\lambda\bigl(du\otimes du-u\nabla^2u\bigr)
=\bigl(\cos^2(kZ)+\sin^2(kZ)\bigr)dZ\otimes dZ
=dZ\otimes dZ.
\]
It follows that
\begin{equation}\label{eq:projection-identities}
\nabla P=0,\qquad P^2=P,\qquad \operatorname{tr}P=1
\end{equation}
on $\mathcal U$.

The set $\mathcal U$ is dense in $M$. Indeed, if its complement contained a nonempty connected open set, then $u$ would be identically $1$ or $-1$ on that set, contradicting the eigenfunction equation. Since $P$ is globally smooth, the identities in \eqref{eq:projection-identities} extend by continuity to all of $M$. The same argument gives \eqref{eq:global-hessian-identity}.

Thus $P$ is a parallel orthogonal projection of rank one on $M$.
\end{proof}

\begin{remark}
The tensor $P$ recovers the distinguished line direction from the gradient of $u$ at regular points and from its Hessian at critical points. Indeed,
\[
P=\frac{du\otimes du}{|\nabla u|^2}\quad\text{on }\mathcal U,
\qquad
P=-\frac u\lambda\nabla^2u\quad\text{on }M\setminus\mathcal U.
\]
In particular, the Hessian of $u$ has rank one at every critical point. The resulting parallel line distribution is globally defined even when it admits no global parallel unit section.
\end{remark}

We now determine the global geometry of a manifold admitting an eigenfunction as in Lemma~\ref{lem:parallel-projection}. The distinction between a local product structure and a global Riemannian product is important here, since the product factors may be identified by nontrivial isometries. See also \cite{Tran2026} for related considerations.

\begin{proposition}\label{prop:global-quotient}
Suppose that $u$ is a first eigenfunction satisfying \eqref{eq:rigidity-eigenfunction}. Then there exists a closed connected Riemannian manifold $(F^{n-1},g_F)$ with nonnegative Ricci curvature such that $M$ is isometric to one of the following quotients of $\mathbb R\times F$ equipped with the product metric.
\begin{enumerate}
\item[\textnormal{(I)}] The quotient by the cyclic group generated by $T(t,x)=(t+L,Ax)$, where $A$ is an isometry of $F$.
\item[\textnormal{(II)}] The quotient by the group generated by $R_0(t,x)=(-t,B_0x)$ and $R_1(t,x)=(L-t,B_1x)$, where $B_0$ and $B_1$ are fixed-point-free isometric involutions of $F$.
\end{enumerate}
In either case, the lift of $u$ to $\mathbb R\times F$ is given, after a translation of the $t$-coordinate, by
\begin{equation}\label{eq:lifted-eigenfunction}
\widetilde u(t,x)=\cos\frac{2\pi t}{L}.
\end{equation}
\end{proposition}

\begin{proof}
Let $\mathcal L=\operatorname{Im}P$ be the parallel line distribution obtained in Lemma~\ref{lem:parallel-projection}.

\medskip
\noindent
\emph{Step 1. Splitting of the universal cover.}
Let $(\widetilde M,\widetilde g)$ be the universal Riemannian cover of $M$. The lift of $\mathcal L$ admits a global parallel unit section $X$, since $\widetilde M$ is simply connected. The one-form $X^\flat$ is parallel and hence closed. Thus there exists a smooth function $t$ on $\widetilde M$ satisfying
\[
dt=X^\flat,\qquad |\nabla t|=1,\qquad \nabla^2t=0.
\]

Let $\Phi_s$ denote the flow of $X$. Since $\widetilde M$ is complete and $X$ is a parallel unit vector field, $\Phi_s$ is defined for every $s\in\mathbb R$ and consists of isometries. Moreover,
\[
t(\Phi_s(y))=t(y)+s.
\]
Writing $\widetilde F=t^{-1}(0)$, the map
\[
\Phi:\mathbb R\times\widetilde F\longrightarrow\widetilde M,
\qquad (s,x)\longmapsto\Phi_s(x)
\]
is a diffeomorphism with inverse $y\mapsto(t(y),\Phi_{-t(y)}(y))$. Since the flow preserves the metric and $X$ is orthogonal to the level sets of $t$, this map is an isometry. Consequently,
\begin{equation}\label{eq:universal-splitting}
(\widetilde M,\widetilde g)\cong
(\mathbb R\times\widetilde F,dt^2+g_{\widetilde F}).
\end{equation}
The manifold $\widetilde F$ is complete and connected, and $\operatorname{Ric}_{\widetilde F}\geq0$.

By \eqref{eq:global-hessian-identity}, the gradient of the lifted eigenfunction $\widetilde u$ is tangent to the distinguished Euclidean factor. Hence $\widetilde u(t,x)=U(t)$ for some smooth function $U$ on $\mathbb R$. The eigenfunction equation and the gradient identity become
\[
U''+\lambda U=0,\qquad (U')^2=\lambda(1-U^2).
\]
After translating the $t$-coordinate, we obtain
\[
\widetilde u(t,x)=\cos(\sqrt{\lambda}\,t)=\cos\frac{2\pi t}{L}.
\]

\medskip
\noindent
\emph{Step 2. The action of the deck transformations.}
Let $\Gamma$ denote the deck transformation group of the universal cover. Since the lifted tensor $P$ is $\Gamma$-invariant, every $\gamma\in\Gamma$ preserves the two orthogonal parallel distributions in \eqref{eq:universal-splitting}. In particular, $\gamma_*X=\varepsilon_\gamma X$ for some $\varepsilon_\gamma\in\{-1,1\}$, which is constant by connectedness. It follows that
\[
t\circ\gamma=\varepsilon_\gamma t+c_\gamma,\qquad
\gamma\circ\Phi_s=\Phi_{\varepsilon_\gamma s}\circ\gamma.
\]
Consequently, every deck transformation has the form
\[
\gamma(t,x)=(\varepsilon_\gamma t+c_\gamma,\varphi_\gamma(x)),
\]
where $\varphi_\gamma$ is an isometry of $\widetilde F$.

The invariance of $\widetilde u$ under $\Gamma$ gives
\[
\cos\frac{2\pi(\varepsilon_\gamma t+c_\gamma)}L
=\cos\frac{2\pi t}L
\qquad\text{for all }t\in\mathbb R.
\]
Hence $c_\gamma\in L\mathbb Z$.

Consider the homomorphism
\[
p:\Gamma\longrightarrow\operatorname{Isom}(\mathbb R),
\qquad p(\gamma)(t)=\varepsilon_\gamma t+c_\gamma,
\]
and set $\Gamma_0=\ker p$ and $G=p(\Gamma)$. We have
\begin{equation}\label{eq:dihedral-subgroup}
G\subset\{t\mapsto\pm t+jL:j\in\mathbb Z\}.
\end{equation}
In particular, $G$ is a discrete subgroup of $\operatorname{Isom}(\mathbb R)$.

The normal subgroup $\Gamma_0$ acts trivially on the Euclidean factor and freely and properly discontinuously on $\widetilde F$. Setting $F=\widetilde F/\Gamma_0$, we obtain an intermediate Riemannian covering
\[
\mathbb R\times\widetilde F\longrightarrow
\mathbb R\times F\longrightarrow M,
\]
whose second covering has deck transformation group $\Gamma/\Gamma_0\cong G$. In particular, $G$ acts freely and properly discontinuously on $\mathbb R\times F$, and its action on the Euclidean factor is faithful.

The projection onto the first factor induces a continuous surjection
\[
\pi:M\longrightarrow\mathbb R/G.
\]
Since $M$ is compact, $\mathbb R/G$ is compact. To see that $F$ is compact, choose a point $t_0\in\mathbb R$ with trivial stabilizer in $G$. There exists an open interval $I$ containing $t_0$ which is disjoint from all its nontrivial translates. The quotient map therefore identifies $I\times F$ with an open neighborhood of the fiber $\pi^{-1}([t_0])$. In particular, this fiber is diffeomorphic to $F$. Being a closed subset of $M$, it is compact. Thus $F$ is a closed connected Riemannian manifold with nonnegative Ricci curvature.

\medskip
\noindent
\emph{Step 3. The fundamental translation length.}
Let $G^+$ be the subgroup of orientation-preserving isometries of $\mathbb R$ in $G$. The compactness of $\mathbb R/G$ implies that $G^+$ is nontrivial. Indeed, otherwise $G$ would consist of at most the identity and a single reflection, and the quotient would be noncompact.

By \eqref{eq:dihedral-subgroup}, the translation subgroup $G^+$ is generated by a translation of length $mL$ for some positive integer $m$. We claim that $m=1$.

If $G$ contains only translations, the function
\[
v(t,x)=\cos\frac{2\pi t}{mL}
\]
is invariant under $G$ and descends to $M$. If $G$ contains a reflection about $t=c$, then $G$ is generated by this reflection and $G^+$. In this case, the function
\[
v(t,x)=\cos\frac{2\pi(t-c)}{mL}
\]
is invariant under $G$ and likewise descends to $M$.

In either case, we obtain a nonconstant eigenfunction on $M$ with eigenvalue
\[
\frac{4\pi^2}{m^2L^2}=\frac{\lambda_1(M)}{m^2}.
\]
The variational characterization of the first nonzero eigenvalue forces $m=1$.

\medskip
\noindent
\emph{Step 4. Classification of the quotient.}
If $G=G^+$, its generator acts on $\mathbb R\times F$ by
\[
T(t,x)=(t+L,Ax)
\]
for some isometry $A$ of $F$. This gives Type~\textnormal{(I)}.

Suppose that $G$ contains a reflection. Since $G$ contains the translation by $L$ and every reflection in $G$ has the form $t\mapsto-t+jL$, it contains both reflections $t\mapsto-t$ and $t\mapsto L-t$. These two reflections generate $G$. Their actions on $\mathbb R\times F$ have the form
\[
R_0(t,x)=(-t,B_0x),\qquad R_1(t,x)=(L-t,B_1x),
\]
where $B_0,B_1$ are isometries of $F$.

Since the action of $G$ on the Euclidean factor is faithful, $R_0^2=R_1^2=\operatorname{Id}$. Hence $B_0$ and $B_1$ are involutions. The freeness of the action on $\mathbb R\times F$ implies that both involutions are fixed-point-free, as is seen by restricting $R_0$ and $R_1$ to the slices $t=0$ and $t=L/2$, respectively. This gives Type~\textnormal{(II)} and completes the proof.
\end{proof}

The quotient descriptions also determine the geometry of the critical set of the extremal eigenfunction. Indeed, in the covering $\mathbb R\times F$, the critical set of $\widetilde u$ is the union of the totally geodesic slices $\{t=jL/2\}$, $j\in\mathbb Z$. In Type~\textnormal{(I)}, the maximum and minimum sets are each isometric, with their induced metrics, to $F$. In Type~\textnormal{(II)}, they are isometric to $F/\langle B_0\rangle$ and $F/\langle B_1\rangle$, respectively.

We next determine when the cosine function in \eqref{eq:lifted-eigenfunction} realizes the first nonzero eigenvalue of the quotient. This requires taking into account the eigenfunctions that vary along the transverse factor $F$.

Let $M$ be a quotient of Type~\textnormal{(I)} or Type~\textnormal{(II)} as described in the Introduction. In Type~\textnormal{(II)}, put $A=B_1\circ B_0$, so that
\[
R_1R_0(t,x)=(t+L,Ax).
\]
Every nontrivial translation in the resulting group acts freely, and every reflection is conjugate to either $R_0$ or $R_1$. Since $B_0$ and $B_1$ are fixed-point-free, the action is free and properly discontinuous. Thus the quotient is a smooth closed Riemannian manifold. Moreover, the corresponding Type~\textnormal{(I)} mapping torus with monodromy $A$ is a Riemannian double cover of the Type~\textnormal{(II)} quotient.

In either case, the function $\cos(2\pi t/L)$ descends to $M$ and is an eigenfunction with eigenvalue $4\pi^2/L^2$.

For each eigenvalue $\mu$ of $-\Delta_F$, let
\[
\mathcal E_\mu(F)=\{\varphi\in C^\infty(F,\mathbb C):-\Delta_F\varphi=\mu\varphi\}.
\]
Since $A$ is an isometry, the pullback $A^*$ preserves $\mathcal E_\mu(F)$ and acts unitarily on it. For $\theta\in(-\pi,\pi]$, write
\[
\mathcal E_{\mu,\theta}(A)
=\{\varphi\in\mathcal E_\mu(F):\varphi\circ A=e^{i\theta}\varphi\}.
\]

\begin{proposition}\label{prop:quotient-spectrum}
Let $M$ be a quotient of Type~\textnormal{(I)} or Type~\textnormal{(II)}. Then $\cos(2\pi t/L)$ is a first eigenfunction of $M$ if and only if
\begin{equation}\label{eq:quotient-spectral-condition}
L^2\mu+\theta^2\geq4\pi^2
\end{equation}
for every $\mu>0$ and every $\theta\in(-\pi,\pi]$ such that $\mathcal E_{\mu,\theta}(A)\neq\{0\}$, subject to the following modification in Type~\textnormal{(II)}. When $\theta=0$, condition \eqref{eq:quotient-spectral-condition} is required only if
\[
\{\varphi\in\mathcal E_\mu(F):
\varphi\circ B_0=\varphi\circ B_1=\varphi\}\neq\{0\}.
\]
In particular, it suffices to examine the finitely many eigenspaces of $F$ corresponding to $0<\mu<4\pi^2/L^2$.
\end{proposition}

\begin{proof}
We first consider Type~\textnormal{(I)}. A smooth function on the quotient lifts to a smooth function $f$ on $\mathbb R\times F$ satisfying
\[
f(t+L,Ax)=f(t,x).
\]
Choose an orthonormal basis of each complex eigenspace $\mathcal E_\mu(F)$ consisting of eigenvectors of $A^*$. For $\varphi\in\mathcal E_{\mu,\theta}(A)$, a function of the form $e^{i\beta t}\varphi(x)$ is invariant under $T$ precisely when $e^{i(\beta L+\theta)}=1$, or equivalently,
\[
\beta=\frac{2\pi j-\theta}{L},\qquad j\in\mathbb Z.
\]
The corresponding eigenvalue of the product Laplacian is $\mu+\beta^2$.

These modes form a complete orthogonal system on the quotient. Indeed, expanding a function in the chosen eigenbasis on $F$, the coefficient corresponding to $\varphi\in\mathcal E_{\mu,\theta}(A)$ satisfies the quasi-periodic boundary condition $c(t+L)=e^{-i\theta}c(t)$. Multiplication by $e^{i\theta t/L}$ reduces this condition to ordinary periodicity, and the assertion follows from Fourier expansion on $[0,L]$.

Consequently, the spectrum of the Type~\textnormal{(I)} quotient consists of the numbers
\begin{equation}\label{eq:mapping-torus-spectrum}
\mu+\frac{(2\pi j-\theta)^2}{L^2},
\qquad j\in\mathbb Z,\quad \mathcal E_{\mu,\theta}(A)\neq\{0\}.
\end{equation}
Since $F$ is connected, the eigenspace corresponding to $\mu=0$ consists of constants and contributes the first positive eigenvalue $4\pi^2/L^2$ in the Euclidean direction. For $\mu>0$, the smallest eigenvalue in \eqref{eq:mapping-torus-spectrum} associated with a given phase $\theta\in(-\pi,\pi]$ is $\mu+\theta^2/L^2$. This proves the criterion in Type~\textnormal{(I)}.

We next consider Type~\textnormal{(II)}. Let $\widehat M$ be the Type~\textnormal{(I)} double cover corresponding to $A=B_1\circ B_0$. Since $R_0TR_0=T^{-1}$, the map $R_0$ induces an isometric involution on $\widehat M$. The spectrum of $M$ is obtained by restricting the Laplacian of $\widehat M$ to the subspace of functions invariant under this involution.

Let $f(t,x)=e^{i\beta t}\varphi(x)$ be a mode in \eqref{eq:mapping-torus-spectrum}. Its pullback by $R_0$ is
\[
f\circ R_0(t,x)=e^{-i\beta t}\varphi(B_0x).
\]
If $\beta\neq0$, the two functions have distinct frequencies in the Euclidean direction. Hence their sum
\[
f(t,x)+f\circ R_0(t,x)
=e^{i\beta t}\varphi(x)+e^{-i\beta t}\varphi(B_0x)
\]
is a nonzero invariant eigenfunction with the same eigenvalue. Thus every eigenvalue in \eqref{eq:mapping-torus-spectrum} arising from a nonzero frequency occurs in the spectrum of the Type~\textnormal{(II)} quotient.

A zero-frequency mode occurs precisely when $j=0$ and $\theta=0$. Such a mode is independent of $t$ and descends to $M$ if and only if its transverse eigenfunction is invariant under both $A$ and $B_0$. Since $A=B_1\circ B_0$, this is equivalent to invariance under both $B_0$ and $B_1$. All remaining modes with $\theta=0$ have $|\beta|\geq2\pi/L$ and therefore cannot produce an eigenvalue below $4\pi^2/L^2$.

This proves the modified criterion in Type~\textnormal{(II)}. The final assertion follows from the discreteness of the spectrum of the closed manifold $F$ and the fact that \eqref{eq:quotient-spectral-condition} holds automatically whenever $\mu\geq4\pi^2/L^2$.
\end{proof}

We are now in a position to complete the proof of the classification theorem.

\begin{proof}[Proof of Theorem~\ref{thm:buser-rigidity}]
The implication $\mathrm{(i)}\Rightarrow\mathrm{(ii)}$ follows from Lemma~\ref{lem:buser-extremal-function}. The implication $\mathrm{(ii)}\Rightarrow\mathrm{(iii)}$ follows from Lemma~\ref{lem:parallel-projection} and Proposition~\ref{prop:global-quotient}. Proposition~\ref{prop:quotient-spectrum} gives the explicit spectral criterion for the quotient in $\mathrm{(iii)}$.

It remains to prove $\mathrm{(iii)}\Rightarrow\mathrm{(i)}$ and to characterize the Cheeger minimizers. Suppose that $M$ is a quotient of Type~\textnormal{(I)} or Type~\textnormal{(II)} for which $\cos(2\pi t/L)$ is a first eigenfunction. Then
$
\lambda_1(M)=\frac{4\pi^2}{L^2}.
$
Let $E$ be the image in $M$ of the invariant region
\[
\widetilde E=\left\{(t,x)\in\mathbb R\times F:
\cos\frac{2\pi t}{L}<0\right\}.
\]

In Type~\textnormal{(I)}, a fundamental domain is given by $[0,L)\times F$, and the region $E$ is represented by $(L/4,3L/4)\times F$. Hence
\[
V=L\operatorname{vol}(F),\qquad
\operatorname{vol}(E)=\frac V2,\qquad
\operatorname{Per}(E)=2\operatorname{vol}(F).
\]
In Type~\textnormal{(II)}, the involution on the corresponding Type~\textnormal{(I)} double cover preserves the region and interchanges its two boundary components. Passing to the quotient divides both the volume and the perimeter by two. Thus in either case,
\[
h(M)\leq\frac{\operatorname{Per}(E)}{\operatorname{vol}(E)}=\frac4L.
\]
On the other hand, Theorem~\ref{thm:sharp-buser} gives
\[
h(M)\geq\frac2\pi\sqrt{\lambda_1(M)}=\frac4L.
\]
Consequently,
\[
h(M)=\frac4L,\qquad
\lambda_1(M)=\frac{\pi^2}{4}h(M)^2.
\]
This proves $\mathrm{(iii)}\Rightarrow\mathrm{(i)}$ and shows that $E$ is a Cheeger minimizer.

Conversely, let $E$ be an arbitrary Cheeger minimizer on a manifold satisfying equality in \eqref{eq:sharp-buser}. By Lemma~\ref{lem:buser-extremal-function}, there exists a first eigenfunction $u$ satisfying \eqref{eq:rigidity-eigenfunction} such that $E=\{u<0\}$ up to a null set. Applying Proposition~\ref{prop:global-quotient} to this particular eigenfunction gives a quotient representation in which $u$ is induced by $\cos(2\pi t/L)$. Hence $E$ is represented by the corresponding half-period region.

Since $|\nabla u|^2=\lambda$ on $\{u=0\}$, zero is a regular value of $u$. Moreover, \eqref{eq:global-hessian-identity} gives $\nabla^2u=0$ along this level set. Thus $\partial\{u<0\}$ is a smooth totally geodesic hypersurface. Its lift is the union of the slices
\[
\left\{t=\frac L4+\frac{jL}2\right\},\qquad j\in\mathbb Z.
\]
In Type~\textnormal{(I)}, these slices project onto two connected components, while in Type~\textnormal{(II)} the reflection interchanges the two components of the double cover and their images coincide. This completes the proof.
\end{proof}

The classification has the following immediate consequence.

\begin{corollary}\label{cor:buser-strict}
Let $(M^n,g)$ be a closed connected Riemannian manifold with nonnegative Ricci curvature. If $\pi_1(M)$ is finite, or if the Ricci tensor is positive definite at some point of $M$, then
\[
\lambda_1(M)<\frac{\pi^2}{4}h(M)^2.
\]
\end{corollary}

\begin{proof}
Equality would imply that the universal cover splits isometrically as $\mathbb R\times\widetilde F$. In particular, the universal cover would be noncompact and the Ricci tensor would have a nontrivial kernel at every point. Both alternatives are therefore excluded.
\end{proof}

\section{Half-volume isoperimetry on flat tori}
\label{sec:flat-tori}

In this section, we apply the sharp Buser inequality and its rigidity theorem to determine the Cheeger constant and solve the half-volume isoperimetric problem on arbitrary flat tori. The essential observation is that the first nonzero eigenvalue of a flat torus is determined by the shortest nonzero vectors of its dual lattice, which also give rise to natural candidates for isoperimetric regions. The rigidity established in Section~\ref{sec:rigidity} allows us to classify all minimizing regions.

Let $\Lambda\subset\mathbb R^n$ be a full-rank lattice and let $T_\Lambda=\mathbb R^n/\Lambda$ be the associated flat torus, equipped with the metric induced by the Euclidean metric. We write
\[
V=\operatorname{vol}(T_\Lambda)=\det\Lambda,\qquad
\Lambda^*=\{\xi\in\mathbb R^n:\langle\xi,\ell\rangle\in\mathbb Z
\text{ for every }\ell\in\Lambda\}.
\]
Denote by $\alpha$ the length of a shortest nonzero vector of $\Lambda^*$ and by $\mathcal S_\Lambda$ the set of all such vectors,
\[
\alpha=\min_{\xi\in\Lambda^*\setminus\{0\}}|\xi|,
\qquad \mathcal S_\Lambda=\{\xi\in\Lambda^*:|\xi|=\alpha\}.
\]

For every nonzero $\xi\in\Lambda^*$, the linear function $x\mapsto\langle\xi,x\rangle$ induces a smooth surjective homomorphism
\[
f_\xi:T_\Lambda\longrightarrow\mathbb R/\mathbb Z,
\qquad f_\xi([x])=\langle\xi,x\rangle\bmod1.
\]
Given an interval $J\subset\mathbb R/\mathbb Z$, we call $E_{\xi,J}=f_\xi^{-1}(J)$ a \emph{slab} associated with $\xi$. We equip $\mathbb R/\mathbb Z$ with its standard metric of circumference one.

\begin{lemma}\label{lem:flat-slab}
Let $\xi\in\Lambda^*$ be a primitive vector. Then every fiber of $f_\xi$ is a connected totally geodesic flat $(n-1)$-torus of area $V|\xi|$, and
\begin{equation}\label{eq:flat-pushforward}
(f_\xi)_\#(d\operatorname{vol})=V\,ds,
\end{equation}
where $ds$ denotes Lebesgue measure on $\mathbb R/\mathbb Z$. In particular, for every interval $J$ of length $|J|\in(0,1)$,
\begin{equation}\label{eq:flat-slab-geometry}
\operatorname{vol}(E_{\xi,J})=V|J|,\qquad
\operatorname{Per}(E_{\xi,J})=2V|\xi|.
\end{equation}
\end{lemma}

\begin{proof}
Since $\xi$ is primitive, $\langle\xi,\Lambda\rangle=\mathbb Z$. Indeed, if $\langle\xi,\Lambda\rangle=d\mathbb Z$ for some integer $d\geq2$, then $\xi/d\in\Lambda^*$, contradicting primitivity. Choose $\ell_0\in\Lambda$ such that $\langle\xi,\ell_0\rangle=1$ and put $\Lambda_\xi=\Lambda\cap\xi^\perp$. Every $\ell\in\Lambda$ admits a unique decomposition
\[
\ell=\bigl(\ell-\langle\xi,\ell\rangle\ell_0\bigr)
+\langle\xi,\ell\rangle\ell_0.
\]
Thus $\Lambda=\Lambda_\xi\oplus\mathbb Z\ell_0$, and $\Lambda_\xi$ is a full-rank lattice in $\xi^\perp$.

For $s\in\mathbb R/\mathbb Z$, choose a representative $\widetilde s\in\mathbb R$. Translation by integer multiples of $\ell_0$ identifies all affine hyperplanes $\{\langle\xi,x\rangle=\widetilde s+j\}$, $j\in\mathbb Z$, in the quotient. Consequently,
\[
f_\xi^{-1}(s)\cong
\{x\in\mathbb R^n:\langle\xi,x\rangle=\widetilde s\}/\Lambda_\xi
\]
with the induced Riemannian metric. In particular, every fiber is a connected totally geodesic flat torus, and all fibers are mutually isometric by translations of $T_\Lambda$.

Since $|df_\xi|=|\xi|$, the coarea formula gives
\[
V|\xi|=\int_{T_\Lambda}|df_\xi|\,d\operatorname{vol}
=\int_{\mathbb R/\mathbb Z}\mathcal H^{n-1}(f_\xi^{-1}(s))\,ds.
\]
The fibers have constant area and the target circle has length one. Hence $\mathcal H^{n-1}(f_\xi^{-1}(s))=V|\xi|$ for every $s$. A further application of the coarea formula yields, for every continuous function $\varphi$ on $\mathbb R/\mathbb Z$,
\[
\int_{T_\Lambda}\varphi(f_\xi)\,d\operatorname{vol}
=V\int_{\mathbb R/\mathbb Z}\varphi(s)\,ds,
\]
which proves \eqref{eq:flat-pushforward}. Finally, the boundary of $E_{\xi,J}$ consists of the two fibers corresponding to the endpoints of $J$. This proves \eqref{eq:flat-slab-geometry}.
\end{proof}

We next characterize the eigenfunctions that can arise from equality in the sharp Buser inequality. Although the first eigenspace of a flat torus may have high multiplicity, the gradient identity imposes a strong restriction on its elements.

\begin{lemma}\label{lem:flat-extremal-eigenfunctions}
Let $u$ be a first eigenfunction on $T_\Lambda$. Then
\begin{equation}\label{eq:flat-gradient-identity}
|\nabla u|^2=\lambda_1(T_\Lambda)(1-u^2)
\end{equation}
if and only if there exist $\xi\in\mathcal S_\Lambda$ and $\theta\in\mathbb R$ such that
\begin{equation}\label{eq:flat-extremal-eigenfunction}
u([x])=\cos(2\pi\langle\xi,x\rangle+\theta).
\end{equation}
\end{lemma}

\begin{proof}
The characters $x\mapsto e^{2\pi i\langle\xi,x\rangle}$, $\xi\in\Lambda^*$, form a complete orthogonal system of eigenfunctions of the Laplacian on $T_\Lambda$, with corresponding eigenvalues $4\pi^2|\xi|^2$. In particular,
\begin{equation}\label{eq:flat-first-eigenvalue}
\lambda_1(T_\Lambda)=4\pi^2\alpha^2.
\end{equation}
It follows immediately that every function of the form \eqref{eq:flat-extremal-eigenfunction} is a first eigenfunction satisfying \eqref{eq:flat-gradient-identity}.

Conversely, suppose that $u$ is a first eigenfunction satisfying \eqref{eq:flat-gradient-identity}. By Lemma~\ref{lem:parallel-projection}, the tensor
\[
P=\frac1{\lambda_1(T_\Lambda)}
\bigl(du\otimes du-u\nabla^2u\bigr)
\]
is a parallel orthogonal projection of rank one satisfying $P(\nabla u)=\nabla u$.

Let $\widetilde u$ and $\widetilde P$ denote the lifts of $u$ and $P$ to the Euclidean universal cover $\mathbb R^n$. Since $\widetilde P$ is parallel, it is a constant orthogonal projection. Hence there exists a unit vector $e\in\mathbb R^n$ such that
\[
\widetilde P=e^\flat\otimes e^\flat,\qquad
\nabla\widetilde u(x)\in\operatorname{span}\{e\}
\quad\text{for every }x\in\mathbb R^n.
\]
It follows that $\widetilde u$ is constant on every affine hyperplane perpendicular to $e$. Thus $\widetilde u(x)=U(\langle e,x\rangle)$ for some smooth function $U$ on $\mathbb R$.

The eigenfunction equation and the gradient identity reduce to
\[
U''+4\pi^2\alpha^2U=0,\qquad
(U')^2=4\pi^2\alpha^2(1-U^2).
\]
Consequently, there exists $\theta\in\mathbb R$ such that
\[
\widetilde u(x)=\cos(2\pi\alpha\langle e,x\rangle+\theta).
\]
Set $\xi=\alpha e$. Since $\widetilde u$ is $\Lambda$-periodic, for every $\ell\in\Lambda$ we have
\[
\cos(2\pi\langle\xi,x\rangle+2\pi\langle\xi,\ell\rangle+\theta)
=\cos(2\pi\langle\xi,x\rangle+\theta)
\qquad\text{for all }x\in\mathbb R^n.
\]
As $\langle\xi,x\rangle$ ranges over $\mathbb R$, this implies $\langle\xi,\ell\rangle\in\mathbb Z$. Hence $\xi\in\Lambda^*$, and $|\xi|=\alpha$ gives $\xi\in\mathcal S_\Lambda$. This proves \eqref{eq:flat-extremal-eigenfunction}.
\end{proof}

\begin{proof}[Proof of Theorem~\ref{thm:flat-torus}]
We first determine the Cheeger constant. Since $T_\Lambda$ is flat, Theorem~\ref{thm:sharp-buser} and \eqref{eq:flat-first-eigenvalue} give
\begin{equation}\label{eq:flat-cheeger-lower}
h(T_\Lambda)\geq\frac2\pi\sqrt{\lambda_1(T_\Lambda)}=4\alpha.
\end{equation}

Conversely, let $\xi\in\mathcal S_\Lambda$. Every shortest nonzero dual lattice vector is primitive, since otherwise it would be a nontrivial integer multiple of a shorter nonzero dual lattice vector. Choose an interval $J\subset\mathbb R/\mathbb Z$ of length $1/2$. By Lemma~\ref{lem:flat-slab},
\[
\operatorname{vol}(E_{\xi,J})=\frac V2,\qquad
\operatorname{Per}(E_{\xi,J})=2V\alpha.
\]
Consequently,
\[
h(T_\Lambda)\leq
\frac{\operatorname{Per}(E_{\xi,J})}{\operatorname{vol}(E_{\xi,J})}
=4\alpha.
\]
Together with \eqref{eq:flat-cheeger-lower}, this proves
\[
h(T_\Lambda)=4\alpha,\qquad
\lambda_1(T_\Lambda)=\frac{\pi^2}{4}h(T_\Lambda)^2.
\]

For every set $E\subset T_\Lambda$ of finite perimeter and volume $V/2$, the definition of the Cheeger constant now gives
\[
\operatorname{Per}(E)\geq\frac V2h(T_\Lambda)=2V\alpha.
\]
Since the slabs constructed above attain this bound, we conclude that
$
I_\Lambda(V/2)=2V\alpha.
$
This proves \eqref{eq:flat-cheeger} and \eqref{eq:flat-half-volume}.

We next classify all equality cases. Let $E$ be any isoperimetric region of volume $V/2$. By the preceding identities,
\[
\frac{\operatorname{Per}(E)}{\operatorname{vol}(E)}
=\frac{2V\alpha}{V/2}=4\alpha=h(T_\Lambda).
\]
Thus $E$ is a Cheeger minimizer. Conversely, since equality holds in the sharp Buser inequality, Lemma~\ref{lem:buser-extremal-function} implies that every Cheeger minimizer has volume $V/2$ and is therefore a half-volume isoperimetric region.

Let $E$ be any such minimizer. By Lemma~\ref{lem:buser-extremal-function}, there exists a smooth first eigenfunction $u$ satisfying
\[
-\Delta u=4\pi^2\alpha^2u,\qquad
|\nabla u|^2=4\pi^2\alpha^2(1-u^2)
\]
such that $E=\{u<0\}$ up to a set of measure zero. Lemma~\ref{lem:flat-extremal-eigenfunctions} gives
\[
u([x])=\cos(2\pi\langle\xi,x\rangle+\theta)
\]
for some $\xi\in\mathcal S_\Lambda$ and $\theta\in\mathbb R$. Hence, up to a null set,
\[
E=\{[x]\in T_\Lambda:\langle\xi,x\rangle\bmod1\in J_\theta\},
\qquad
J_\theta=\{s\in\mathbb R/\mathbb Z:\cos(2\pi s+\theta)<0\}.
\]
The set $J_\theta$ is an interval of length $1/2$. Conversely, every slab of this form attains equality by Lemma~\ref{lem:flat-slab}. This proves the classification in \eqref{eq:flat-slab}. In particular, every minimizing region admits a smooth representative whose boundary consists of two parallel totally geodesic $(n-1)$-dimensional flat tori.

Finally, we determine when two minimizing slabs are related by a translation. For $y\in T_\Lambda$, let $\tau_y$ denote translation by $y$. Then
\[
\tau_y(E_{\xi,J})=E_{\xi,J+f_\xi(y)},\qquad
E_{-\xi,J}=E_{\xi,-J}.
\]
Since $f_\xi$ is surjective, all half-volume slabs associated with the same unoriented direction $\{\xi,-\xi\}$ are translates of one another.

Conversely, suppose that $E_{\xi,J}$ and $E_{\eta,K}$ are translates of one another up to a null set, where $\xi,\eta\in\mathcal S_\Lambda$. Taking $J$ and $K$ to be open intervals, the corresponding slabs coincide with their density-one representatives. Their equality up to translation and a null set therefore implies equality of the open representatives after translation. In particular, their smooth boundaries are translates of one another. Since translations preserve tangent spaces under the canonical parallel identification of the tangent spaces of $T_\Lambda$, we obtain $\xi^\perp=\eta^\perp$. As $|\xi|=|\eta|=\alpha$, it follows that $\eta=\pm\xi$.

Thus the translation classes of half-volume isoperimetric regions are in one-to-one correspondence with the antipodal pairs of shortest nonzero dual lattice vectors. In particular, the minimizing region is unique up to translation if and only if the shortest nonzero dual lattice vector is unique up to sign.
\end{proof}

The preceding classification gives a direct relation between the multiplicity of the first eigenvalue and the number of geometrically distinct families of minimizing regions, where regions are identified under translations.

\begin{corollary}\label{cor:flat-multiplicity}
Let $m_1(T_\Lambda)$ denote the multiplicity of the first nonzero eigenvalue of $T_\Lambda$. Then the number of translation classes of half-volume isoperimetric regions, equivalently of Cheeger minimizers, is
$
\frac12m_1(T_\Lambda).
$
In particular, the half-volume isoperimetric region is unique up to translation if and only if $m_1(T_\Lambda)=2$.
\end{corollary}

\begin{proof}
By Fourier decomposition, the real first eigenspace of $T_\Lambda$ is spanned by the functions
\[
\cos(2\pi\langle\xi,x\rangle),\qquad
\sin(2\pi\langle\xi,x\rangle),
\]
where $\xi$ ranges over a set of representatives of $\mathcal S_\Lambda/\{\pm1\}$. These functions are mutually orthogonal. Hence $m_1(T_\Lambda)=|\mathcal S_\Lambda|$. The assertion follows from the classification in Theorem~\ref{thm:flat-torus}.
\end{proof}

\begin{remark}[Rectangular flat tori]
Suppose that $\Lambda$ admits an orthogonal basis of lengths $0<a_1\leq\cdots\leq a_n$. Then $\alpha=1/a_n$, and Theorem~\ref{thm:flat-torus} recovers the classical formulas
\[
h(T_\Lambda)=\frac4{a_n},\qquad
I_\Lambda(V/2)=2a_1\cdots a_{n-1}.
\]
Every half-volume isoperimetric region is a slab perpendicular to a longest coordinate direction. In particular, the minimizing region is unique up to translation precisely when $a_{n-1}<a_n$. For the standard cubic torus, there are exactly $n$ translation classes of minimizing regions, corresponding to the $n$ coordinate directions.
\end{remark}

\begin{remark}[The mapping torus structure]
The equality cases on flat tori admit an explicit interpretation in terms of the quotient description in Theorem~\ref{thm:buser-rigidity}. Fix $\xi\in\mathcal S_\Lambda$ and put
\[
e=\frac{\xi}{\alpha},\qquad L=\frac1\alpha,\qquad
F=\xi^\perp/(\Lambda\cap\xi^\perp).
\]
Choose $\ell_0\in\Lambda$ such that $\langle\xi,\ell_0\rangle=1$ and write $\ell_0=Le+w$ with $w\in\xi^\perp$. Under the orthogonal decomposition $\mathbb R^n=\mathbb Re\oplus\xi^\perp$, the flat torus is isometric to the mapping torus
\[
T_\Lambda\cong(\mathbb R\times F)/\langle T\rangle,
\qquad T(t,x)=(t+L,x+[w]).
\]
The corresponding monodromy is a translation of $F$, and the function $\cos(2\pi t/L)$ is a first eigenfunction. The minimizing slabs are precisely the half-period regions in these quotient representations as $\xi$ ranges over the shortest nonzero dual lattice vectors.

In particular, equality in the sharp Buser inequality holds on every flat torus, including those whose lattices admit no nontrivial orthogonal decomposition.
\end{remark}

\medskip
\noindent\textbf{Declaration of AI use.}
The main results of this paper emerged from extensive discussions with ChatGPT on a related problem in comparison geometry. The authors have carefully verified the mathematical content of the manuscript and assume full responsibility for its accuracy and correctness.

\end{document}